\documentclass[12pt]{article} 

\usepackage{amsmath}
\usepackage{latexsym}
\usepackage{url}
\usepackage{color}
\numberwithin{equation}{section}

\def\R{{\bf R}}

\def\d{\displaystyle}
\def\e{{\varepsilon}}

\newtheorem{thm}{Theorem}[section]

\newtheorem{lem}{Lemma}[section]

\newtheorem{rem}{Remark}[section]
\newtheorem{Def}{Definition}[section]

\title{Blow-up for semiilinear wave equations of spatial derivatives with spatial weights\\
in high dimensions}

\author{
Zachary Maeder-Wolland
\footnote{The third year of undergraduate course,
Department of Mathematics, UCLA,
520 Portola Plaza, Box 951555, Los Angeles, CA90095-1555, USA.
e-mail: zmaederwolland@g.ucla.edu.}
\ and
Hiroyuki Takamura
\footnote{Mathematical Institute,
Tohoku University,
Aoba, Sendai 980-8578, Japan.
e-mail: hiroyuki.takamura.a1@tohoku.ac.jp}
}
\date{
\[
\begin{array}{ll}
\mbox{\footnotesize{\bf Keywords:}}
& \mbox{\footnotesize semilinear wave equation, blow-up,}\\
& \mbox{\footnotesize spatial derivative, spatial weight, lifespan}\\
\mbox{\footnotesize{\bf MSC2020:}}
& \mbox{\footnotesize primary 35L71, secondary 35B44}\\
\end{array}
\]
}

\begin{document}
\maketitle


\begin{abstract}
This paper studies the upper bound of the lifespan of energy solutions
of the initial value problems for semilinear wave equations
with spatial derivatives and spatial weights.
Following Rammaha (1995),
one-dimensional case was recently obtained by Ren, Lai, Sasaki and Takamura (2026) with its sharpness.
Here we extend such a result to higher dimensional case.
Our method is based on a special choice of the test function in the weak form of the solution
which has been developed by Mitidieri and Pokhozhaev (2001), Yordanov and Zhang (2006),
Ikeda, Sobajima and Wakasa (2019).
\end{abstract}


\section{Introduction}
We are concerned with the Cauchy problems for semilinear wave equations
of spatial derivatives with spatial weights, 
\begin{equation}
\label{IVP}
\left\{
\begin{array}{ll}
u_{tt}(x,t)-\Delta u(x,t)=\d\frac{|\nabla u(x,t)|^p}{\langle x \rangle^a}
& \mbox{in}\ \R^n\times(0,T)\\
u(x,0)=\e f(x),\ u_t(x,0)=\e g(x), & x\in\R^n,
\end{array}
\right.
\end{equation}
where $T>0,\ p>1$ and $\langle x\rangle:=\sqrt{1+|x|^2}$.
The data, $f$ and $g$ are smooth functions of compact support
and $\varepsilon>0$ is a "small" parameter.
\par
The equation in (\ref{IVP}) with $p=2$ and $a=0$ is arising in the Effective Field Theory
of the cosmology and has been studied in the context of the blow-up profile of large solutions.
See Eckmann, Hassani, and Zaag \cite{EHZ2023},
Ghoul, Liu, Masmoudi \cite{GLM} for $n=1$,
and Del Pino, Gough and Musso \cite{DGM} for $n\ge2$.
Also, the case of $n=1$ and $a=0$ is interesting in the research direction to the blow-up boundary
as there is no point-wise positivity of the solution.
See Sasaki \cite{Sasaki2018} for such an analysis on the nonlinear term $|u_t|^p$.
\par
In contrast, we are interested in the estimates of the lifespan $T(\e)$,
the maximal existence time of solutions of (\ref{IVP}).
It is obtained in Sasaki, Takamatsu and Takamura \cite{STT2023} that the classical solution of $T(\e)$
for $n=1$ and $a=0$  satisfies
\begin{equation}
\label{lifespan_auto1}
c\e^{-(p-1)}\le T(\e)\le C\e^{-(p-1)},
\end{equation}
where $c$ and $C$ are positive constants independent of $\e$.
The lower bound which means the long-time existence of the solution is established for all data,
but the upper bound which means the finite-time blow-up of the solution is proven
by special data with some positivity. 
They employ John's iteration argument \cite{John1979} for the lower bound
and Rammaha's functional method \cite{Rammaha95, Rammaha97} for the upper bound.
We note that the proof of the lower bound has a small error on the setting of the function space
which is corrected by Haruyama, Sasaki and Takamura \cite{HST}. 
Later, the upper bound of this result is extended for $n\ge2$ and $a=0$
by Shao, Takamura and Wang \cite{STW2025}
with a modified Rammaha's functional to obtain that
\begin{equation}
\label{lifespan_auton}
T(\e)\le
\left\{
\begin{array}{cl}
C\e^{-(p-1)/\{1-(n-1)(p-1)/2\}} & \mbox{for}\ 1<p<(n+1)/(n-1),\\
\exp\left(C\e^{-(p-1)}\right) & \mbox{for}\ p=(n+1)/(n-1).
\end{array}
\right.
\end{equation}
Also Sasaki, Shao and Takamura \cite{SST2025} simplify its proof for the critical case
by the slicing method which was introduced by Agemi, Kurokawa and Takamura \cite{AKT2000}.
We note that the critical number $(n+1)/(n-1)$ is known as Glassey exponent.
See Zhou \cite{Zhou2001}, Hidano, Wang and Yokoyama \cite{HWY2012} for this direction
of the nonlinear term $|u_t|^p$, for which, Kitamura, Morisawa and Takamura \cite{KMT2023} and Kitamura \cite{Kitamura2026} have studied non-autonomous equations.

\par
This paper is devoted to the non-autonomous case in (\ref{IVP}).
Recently, Lai, Ren, Sasaki and Takamura \cite{LRST2026} have studied such a case and obtain that
\begin{equation}
\label{lifespan_nonauto1}
\left\{
\begin{array}{cl}
c\e^{-(p-1)/\{1-a\}}\le T(\e)\le C\e^{-(p-1)/\{1-a\}} & \mbox{for}\ a<1,\\
\exp\left(c\e^{-(p-1)}\right)\le T(\e)\le\exp\left(C\e^{-(p-1)}\right) & \mbox{for}\ a=1,\\
T(\e)=\infty & \mbox{for}\ a>1
\end{array}
\right.
\end{equation}
including the case of $a=0$, namely the estimate (\ref{lifespan_auto1}).
They employ the iteration argument of the functional
which was firstly introduced by Lai and Takamura \cite{LT2018}.
It is remarkable that some special condition on the initial data
leads to a deep relation with the blow-up result of ordinary differential inequality
by Li and Zhou \cite{LZ1995} which proves the blow-up of solutions of
semilinear classical damped wave equations.
Its proof in \cite{LRST2026} is organized also by iteration argument for associate integral inequality
with exponential integrands which was firstly introduced by Chen and Palmieri \cite{CP2020}.

\par
Our purpose in this paper is to obtain the extension of (\ref{lifespan_nonauto1}) to $n\ge2$
which is also the non-autonomous case of (\ref{lifespan_auton}), that is,
\begin{equation}
\label{lifespan_nonauton}
T(\e)\le
\left\{
\begin{array}{cl}
C\e^{-(p-1)/\{\delta(p,n)-a\}} & \mbox{for}\ a<\delta(p,n),\\
\exp\left(C\e^{-(p-1)}\right) & \mbox{for}\ a=\delta(p,n),
\end{array}
\right.
\end{equation}
where we set
\begin{equation}
\label{delta}
\delta(p,n):=\frac{n+1-(n-1)p}{2}.
\end{equation}
We note that (\ref{lifespan_nonauton}) is established not only for classical solutions
but also for energy solutions.
Our strategy here is a special choice of the test function in the weak form
which was introduced by Mitidieri and Pohozaev \cite{MP2001}
and has been developed by Yordanov and Zhang \cite{YZ2006},
Ikeda, Sobajima and Wakasa \cite{ISW2019}.

\par
This paper is organized as follows.
The precise statement of our result is placed in Section 2
and its proof splits into two cases.
Section 3 is devoted to the subcritical case and
Section 4 is devoted to the critical case.

\par
This work was completed during the first author's stay
(April-September, 2026) at Tohoku University, Japan
organized by International Research Training STEM Program, JYPE 2026.


\section{Statement of result}
First, let us define the energy solution of our problem (\ref{IVP}).

\begin{Def}
We say that $u=u(x,t)$ is a weak solution of (\ref{IVP}) in $[0,T)$ if
\[
u\in C([0,T),H^1(\R^n))\cap C([0,T),L^2(\R^n))\cap L^p_{\text{loc}}(\R^n\times(0,T))
\]
satisfies
\begin{equation}
\label{def_weaksol}
\begin{array}{l}
\d\e\int_{\R^n}(f(x)\phi_t(x,0)-g(x)\phi(x,0))dx\\
\d+\e\int_{\R^n}(u_t(x,t)\phi(x,t)-u(x,t)\phi_t(x,t))dx\\
\d+\int_0^t\int_{\R^n}u(x,s)(\phi_{ss}(x,s)-\Delta\phi(x,s))dxds\\
\d=\int_0^t\int_{\R^n}\frac{|\nabla u(x,s)|^p}{\langle x\rangle^a}\phi(x,s)dxds,\\
\end{array}
\end{equation}
for all $\phi\in C_0^\infty(\R^n\times [0,T))$ and for all $t\in [0,T)$.
\end{Def}

\noindent
Our result is formulated as follows.

\begin{thm}
\label{thm:main}
Let $n\ge2,\ a\le \delta (p,n)$ and $u=u(x,t)$ be a weak solution of (\ref{IVP}) in $[0,T)$.
Assume that $f$ and $g$ satisfy
\begin{equation}
\label{condi:positive}
I_0:=\int_{\R^n}(f+g)\bigg(\int_{S^{n-1}}e^{x\cdot\omega}dS_\omega \bigg)dx>0.  
\end{equation}
Then, there is a positive constant $\e_0=\e_0(f,g,R_0,a,p,n)$ such that
$u$ cannot exists as far as $T$ satisfies
\begin{equation}
\label{estimate:T}
T>
\left\{
\begin{array}{cl}
C\e^{-(p-1)/\{\delta(p,n)-a\}} & \mbox{if}\ a<\delta(p,n),\\
\exp (C\e^{-(p-1)}) & \mbox{if }\ a=\delta(p,n)
\end{array}
\right.
\end{equation}
for all $\varepsilon\in (0,\varepsilon_0]$, where $C$ is a positive constant independent of $\varepsilon$.
\end{thm}

\begin{rem}
Due to the definition of $T(\e)$, it is trivial that (\ref{estimate:T}) implies(\ref{lifespan_nonauton}).
The assumptions of Theorems 2.1 and 2.2 in Lai, Ren, Sasaki and Takamura \cite{LRST2026},
each separately imply $I_0>0$ in the case of $n=1$.
See  Remark 2.2 in \cite{LRST2026}.
\end{rem}


\section{Proof for the subcritical case}
In this section, we will deal with the case of $a<\delta(p,n)$.
Let $u=u(x,t)$ be a weak solution of (\ref{IVP}).
It is well-known that we may assume
\begin{equation}
\label{supp}
\operatorname{supp}u\subset \{(x,t)\in\R^n\times[0,T):|x|\le t+R_0\}
\end{equation}
for some $R_0>1$ if supp$(f,g)\subset\{x\in\R^n:|x|\le R_0\}$.
In what follows, $C$ stands for a positive constant which may change from line to line
that depends on possibly $R_0,p,a,f,g,n$, but not on $\e$.
It is no loss of generality to assume $T>1$,
as otherwise the result follows by taking $\e_0$ sufficiently small.

\par
Following Ikeda, Sobajima and Wakasa in \cite{ISW2019},
let $\eta(s)\in C_0^\infty ([0,\infty))$ satisfy
\[
\eta(s):=
\left\{
\begin{array}{ll}
0 & (s> 1),\\
\text{decreasing} & (1/2<s<1),\\
1 & (0< s<1/2)
\end{array}
\right.
\]
and $\eta ^*(s)\in L^\infty ([0,\infty))$ satisfy
\[
\eta^*(s):=
\left\{
\begin{array}{ll}
0 & (s<1/2),\\
 \eta(s) & (s\ge1/2).
\end{array}
\right.
\]
Define for any $R\in[1,T)$,
\begin{equation}
\label{eta}
\eta_R(s):=\eta\left(\frac{s}{R}\right)^k\quad\text{and}\quad\eta^*_R(s):=\eta^*\left(\frac{s}{R}\right)^k,
\end{equation}
and choose $k>2p'=2p/(p-1)$.
We employ the following Lemma.

\begin{lem} [Lemma 3.1 in \cite{ISW2019}]
\label{lem:ISW}
Let $\eta_R$ be the one in (\ref{eta}).
Then, the following inequalities hold.
\begin{equation}
\label{estimate:eta}
\begin{array}{l}
\d|\partial _t\eta_R(s)|\le\frac{k\|\eta '\|_\infty}{R}\eta_R^*(s)^{1-1/k},\\
\d|\partial^2 _t\eta_R(s)|\le\frac{k\{(k-1)\|\eta '\|_\infty^2+\|\eta ''\eta\|_\infty\}}{R^2}\eta_R^*(s)^{1-2/k}.
\end{array} 
\end{equation}   
\end{lem}

\par
We will also use a test function introduced by Yordanov and Zhang \cite{YZ2006}.
Define $\varphi(x,t)\in C_0^\infty(\R^n\times[0,T))$ by
\[
\varphi(x,t):=e^{-t}\int_{S^{n-1}}e^{x\cdot\omega}dS_\omega.
\]
We make the following observations:
\begin{equation}
\label{varphi}
\varphi_{tt}(x,t)=\varphi(x,t)=\Delta\varphi(x,t),\quad
|\nabla\varphi(x,t)|\le\varphi(x,t)
\end{equation}
Moreover, as detailed in Lemma 2.1 of \cite{YZ2006}, we have an estimate,
\begin{equation}
\label{asymptotic:varphi}
\varphi(x,t)\sim C|x|^{-\frac{n-1}{2}}e^{|x|-t}\:\text{ as }\:|x|\rightarrow\infty.
\end{equation}
We therefore find that,
\begin{equation}
\label{estimate:varphi}
\begin{array}{ll}
\d \int_{|x|\le t+R_0}\varphi(x,t) dx
&\d\le Ce^{-t}\int_0^{t+R_0}(1+r)^{-\frac{n-1}{2}}e^rr^{n-1}dr\\
&\d \le Ce^{R_0}(t+R_0)^{\frac{n-1}{2}}.
\end{array}
\end{equation}

\par
Now, for any $R\in[1,T)$, let
\begin{equation}
\label{Psi}
\Psi(x,t):=\varphi(x,t)\eta_R(t)\in C^\infty(\R^n\times[0,T)).
\end{equation}
By the definition of a weak solution, letting $t\rightarrow T$ in Definition \ref{def_weaksol} yields
\[
\begin{array}{l}
\d\varepsilon\int_{\R^n}(f(x)\Psi_t(x,0)-g(x)\Psi(x,0))dx\\
\d+\int_0^T\int_{\R^n}u(x,t)(\Psi_{tt}(x,t)-\Delta\Psi(x,t))dxdt\\
\d=\int_0^T\int_{\R^n}\frac{|\nabla u(x,t)|^p}{\langle x\rangle^a}\Psi(x,t)dxdt
\end{array}
\]
which implies
\[
\begin{array}{l}
\d\varepsilon I_0+\int_0^T\int_{\R^n}\frac{|\nabla u(x,t)|^p}{\langle x\rangle^a}\Psi(x,t)dxdt\\
\d=\int_0^T\int_{\R^n}u(x,t)(\Psi_{tt}(x,t)-\Delta\Psi(x,t))dxdt.
\end{array}
\]
Observe that
\begin{equation}
\label{id_Psi}
\Psi_{tt}(x,t)-\Delta\Psi(x,t)=\varphi(x,t)\{(\eta_R)_{tt}(t)-2(\eta_R)_t(t)\}.
\end{equation}
From (\ref{supp}), (\ref{varphi}), (\ref{id_Psi}) and integration by parts, it follows that
\[
\begin{array}{l}
\d\varepsilon I_0+\int_0^T\int_{\R^n}\frac{|\nabla u(x,t)|^p}{\langle x\rangle^a}\Psi(x,t)dxdt \\
\d\le\int_0^T(2|(\eta_R)_t(t)|+|(\eta_R)_{tt}(t)|)\int_{\R^n}|\nabla u(x,t)|\varphi(x,t)dxdt.
\end{array}
\]
Then, employing Lemma \ref{lem:ISW}, we have
\[
\begin{array}{l}
\d\varepsilon I_0+\int_0^R\int_{\R^n}\frac{|\nabla u(x,t)|^p}{\langle x\rangle^a}\Psi(x,t)dxdt\\
\d\le R^{-1}\left(2k\|\eta '\|_\infty\|\eta\|_\infty+\frac{k\{(k-1)\|\eta '\|_\infty^2+\|\eta ''\eta\|_\infty\}}{R}\right)\\
\d\quad\times\int_{R/2}^R\int_{\R^n}\eta_R^*(t)^{1-2/k}|\nabla u(x,t)|\varphi(x,t)dxdt\\
\end{array}
\]
which implies
\begin{equation}
\label{basic_estimate}
\begin{array}{l}
\d\varepsilon I_0+\int_0^R\int_{\R^n}\frac{|\nabla u(x,t)|^p}{\langle x\rangle^a}\Psi(x,t)dxdt\\
\d\le CR^{-1}\int_{R/2}^R\int_{\R^n}\eta_R(t)^{1/p}|\nabla u(x,t)|\varphi(x,t)dxdt.
\end{array}
\end{equation}

\par
From now on, we will deal with two cases separately. 
\vskip10pt
\par\noindent
\textbf{Case 1:} $\delta(p,n)>0$ and $0\le a<\delta(p,n)$.
\par
Employing (\ref{supp}), (\ref{asymptotic:varphi}) and H\"older's inequality to (\ref{basic_estimate}), we find that
\[
\begin{array}{l}
\d\varepsilon I_0+\int_0^R\int_{R^n}\frac{|\nabla u(x,t)|^p}{\langle x\rangle^a}\Psi(x,t)dxdt\\
\d\le CR^{-1}\left(\int_{R/2}^R\int_{\R^n}\frac{|\nabla u(x,t)|^p}{\langle x\rangle ^a}\Psi(x,t)dxdt\right)^{1/p}\\
\d\quad\times\left(\int_{R/2}^R\int_{\{|x|\le t+R_0\}}\varphi(x,t)\langle x\rangle ^{a/(p-1)} dxdt\right)^{1/p'}\\
\d\le CR^{-1}\left(\int_{R/2}^R\int_{\R^n}\frac{|\nabla u(x,t)|^p}{\langle x\rangle ^a}\Psi(x,t)dxdt\right)^{1/p}\\
\d\quad\times\left(\int_{R/2}^R\langle t\rangle ^{a/(p-1)} (t+R_0)^{(n-1)/2}dt\right)^{1/p'}\\
\d\le CR^{(1/p')\{a/(p-1)+(n+1)/2\}-1}
\left(\int_{R/2}^R\int_{\R^n}\frac{|\nabla u(x,t)|^p}{\langle x\rangle ^a}\Psi(x,t)dxdt\right)^{1/p}.
\end{array}   
\]
Finally, by Young's inequality, we have
\[
\begin{array}{l}
\d\varepsilon I_0+\int_0^R\int_{\R^n}\frac{|\nabla u(x,t)|^p}{\langle x\rangle^a}\Psi(x,t)dxdt\\
\d\le CR^{-\{2p-(n+1)(p-1)-2a\}/\{2(p-1)\}}
+\frac{1}{p}\int_{R/2}^R\int_{\R^n}\frac{|\nabla u(x,t)|^p}{\langle x\rangle ^a}\Psi(x,t)dxdt.
\end{array}   
\]
From here, as long as $\varepsilon\in (0,\varepsilon_0]$, it follows that $u$ cannot exist insofar as
\[
T\ge C\varepsilon^{-(p-1)/\{\delta(p,n)-a\}}
\]
by contradiction to $I_0>0$ letting $R\rightarrow\infty$ because of
\[
\frac{2p-(n+1)(p-1)-2a}{2(p-1)}=\frac{\delta(p,n)-a}{p-1}>0.
\]

\vskip10pt
\par\noindent
\textbf{Case 2:} $a<\min\{\delta(p,n),0\}$.
\newline
If $a<0$, we obtain an estimate,
\[
\begin{array}{l}
\d\varepsilon I_0+\int_0^R\int_{\R^n}\frac{|\nabla u(x,t)|^p}{\langle x\rangle^a}\Psi(x,t)dxdt\\
\d\le CR^{-1}\left(\int_{R/2}^R\int_{\R^n}\frac{|\nabla u(x,t)|^p}{\langle x\rangle ^a} dxdt\right)^{1/p}\\
\d\quad\times\left(\int_{R/2}^R\int_{\{|x|\le t+R_0\}}\varphi(x,t)\langle x\rangle ^{a/(p-1)} dxdt\right)^{1/p'}\\
\d\le CR^{-1}\left(\int_{R/2}^R\int_{\R^n}\frac{|\nabla u(x,t)|^p}{\langle x\rangle ^a}\Psi(x,t)dxdt\right)^{1/p}\\
\d\quad\times\left[\left(\int_{R/2}^R\int_{\{|x|\le t/2\}}
+\int_{R/2}^R\int_{\{t/2\le |x|\le t+R_0\}}\right)
\varphi(x,t)\langle x\rangle ^{a/(p-1)}dxdt\right]^{\frac{1}{p'}}.
\end{array}    
\]
Observe with (\ref{asymptotic:varphi}) that
\[
\int_{\{|x|\le t/2\}}\varphi(x,t)\langle x\rangle ^{a/(p-1)}dx\le Ce^{R_0}(1+t)^{(n+1)/2}e^{-t/2}.
\]
Here, the exponential decay allows us to find that
\[
\int_{\{|x|\le t/2\}}\varphi(x,t)\langle x\rangle ^{a/(p-1)} dx
\le C\langle t\rangle ^{a/(p-1)}(t+R_0)^{(n-1)/2}.
\]
This is the key estimate for $a<0$.
By logic equivalent to that in the first case, we also have
\[
\int_{\{t/2\le |x|\le t+R_0\}}\varphi(x,t)\langle x\rangle ^{a/(p-1)} dx
\le C \langle \frac{t}{2}\rangle ^{a/(p-1)}(t+R_0)^{(n-1)/2}.
\]
Once we establish
\[
\int_{\{|x|\le t+R_0\}}\varphi(x,t)\langle x\rangle ^{a/(p-1)} dxdt
\le C\int_{R/2}^R\langle t\rangle ^{a/(p-1)}(t+R_0)^{(n-1)/2}dt,
\]
the remaining part is completely the same as the first case,
so that the proof of Theorem \ref{thm:main} for the subcritical case is ended now.
\hfill$\Box$


\section{Proof for the critical case}
We deal with the case of $a=\delta(p,n)$ here.
It is now no loss of generality to assume $T>2e$, taking $\varepsilon_0$ sufficiently smaller.
For the critical case, we take inspiration from the special kinds of cutoff test functions
used in Ikeda, Sobajima and Wakasa \cite{ISW2019}.
For any $R\in[2e,T)$, define functions $\beta_R\in C_0^\infty ([0,\infty))$
and $\beta^*_R\in L^\infty ((0,\infty))$ as follows.
\begin{equation}
\label{beta}
\beta_R(s):=\eta \left(\frac{\log\langle s\rangle}{\log R}\right)^k\:\text{ and }
\quad
\beta_R^*(s):=\eta^* \left(\frac{\log\langle s\rangle}{\log R}\right)^k,
\end{equation}
where $\eta$ is the one in Section 3.
Note that
\[
\mbox{supp}\beta_R^*\subset[(R-1)^{1/2},(R^2-1)^{1/2}]\subset[(R-1)^{1/2},R].
\]
\newline
Similarly to Lemme \ref{lem:ISW}, we have the following lemma.

\begin{lem}
\label{lem:beta}
$\beta_R$ defined in (\ref{beta}) satisfies the following inequalities.
\begin{equation}
\label{estimate_beta}
\begin{array}{l}
\d|\partial_{s}\beta_R(s)|\le \frac{k\|\eta '\|_\infty}{\log R}\cdot\frac{\beta_R^*(s)^{1-1/k}}{\langle s\rangle}\\
\d|\partial_{ss}\beta_R(s)|\le\frac{k}{\log R}\{(k-1)\|\eta '\|_\infty^2+\|\eta ''\eta\|_\infty+\|\eta'\eta\|_\infty\}
\frac{\beta_R^*(s)^{1-2/k}}{\langle s\rangle^2}.
\end{array}
\end{equation}  
\end{lem}

\par\noindent
{\bf Proof.} This lemma follows from simple computations, so that we omit the proof.
\hfill$\Box$

\vskip10pt
Let us define
\[
\Phi(x,t):=\varphi(x,t)\beta_R(t)\in C^\infty(\R^n\times[0,T)),
\]
where $\varphi$ is the one in Section 3.
Again we have
\[
\Phi_{tt}-\Delta\Phi=\varphi\{(\beta_R)_{tt}-2(\beta_R)_t\}.
\]
As much of the argument that follows is similar to what is above, we will omit the repetitive details.
With Lemma \ref{lem:beta}, alongside the H\"older's and Young's inequalities, we find
\[
\begin{array}{l}
\d\varepsilon I_0+\int_0^R\int_{\R^n}\frac{|\nabla u(x,t)|^p}{\langle x\rangle^a}\Phi(x,t)dxdt \\
\d\le C(\log R)^{-1}\int_{(R-1)^{1/2}}^R\int_{\R^n}
\frac{\beta_R(t)^{1/p}}{\langle t\rangle}|\nabla u(x,t)|\varphi(x,t) dxdt\\
\d\le C(\log R)^{-1}\left(\int_{(R-1)^{1/2}}^R\int_{\R^n}
\frac{|\nabla u(x,t)|^p}{\langle x\rangle^a}\Phi(x,t)dxdt\right)^{1/p}\\
\d\quad\times\left(\int_{(R-1)^{1/2}}^R\int_{\{|x|\le t+R_0\}}\varphi(x,t)
\langle t\rangle^{-p/(p-1)}\langle x\rangle ^{a/(p-1)} dxdt\right)^{1/p'}.
\end{array}   
\]
Now, if $a=\delta(p,n)\ge 0$ we have
\[
\begin{array}{l}
 \d\int_{(R-1)^{1/2}}^R\int_{\{|x|\le t+R_0\}}\varphi(x,t)
 \langle t\rangle^{-p/(p-1)}\langle x\rangle ^{a/(p-1)}dxdt\\
\d\le C\int_1^R\langle t\rangle^{(a-p)/(p-1)}(t+R_0)^{(n-1)/2} dt\le C\int_1^R\frac{1}{t}dt
\end{array}
\]
since
 \[
 \frac{a-p}{p-1}+\frac{n-1}{2}=\frac{\delta(p,n)-p}{p-1}+\frac{n-1}{2}=-1.
 \]
 By Young's inequality,
\[
\begin{array}{l}
\d\varepsilon I_0+\int_0^R\int_{\R^n}\frac{|\nabla u(x,t)|^p}{\langle x\rangle^a}\Phi(x,t)dxdt\\
\d\le C (\log R)^{1-p'}+\frac{1}{p}\int_{(R-1)^{1/2}}^R
\int_{\R^n}\frac{|\nabla u(x,t)|^p}{\langle x\rangle ^a}\Phi(x,t) dxdt.
\end{array}
\]
Therefore, the same argument as Section 3 leads to a contradiction if
\[
T>\exp\left(C\varepsilon^{-(p-1)}\right).
\]

\par
On the other hand, if $a=\delta(p,n)\le 0$, we follow an identical process to that in Section 3, using that
\[
\int_{\{|x|\le t/2\}}\varphi(x,t)\langle x\rangle ^{a/(p-1)}dx\le C(1+t)^{(n+1)/2}e^{-t/2}     
\]
and that
\[
\int_{\{t/2\le |x|\le t+R_0\}}\varphi(x,t)\langle x\rangle^{a/(p-1)}dx
\le C\langle \frac t2\rangle ^{a/(p-1)}(t+R_0)^{(n-1)/2}   
\]
to achieve the same contradiction. Hence we get the critical bound on the lifespan as desired.
Therefore the theorem is proven by taking $\varepsilon_0>0$ sufficiently small, where the sufficient smallness depends only possibly on $R_0,p,a,f,g$.
\hfill$\Box$


\section*{Declaration of AI use}
The authors never use AI in this article.

\section*{Acknowledgement}
\par
The first author is supported by the JASSO program for scholarship funding.
The second author is partially supported
by the Grant-in-Aid for Scientific Research (A) (No.22H00097)
and (C) (No.24K06819), Japan Society for the Promotion of Science,
and by the Science Committee of the Ministry of Education and Science of the
Republic of Kazakhstan (grant no.AP26195417).


\bibliographystyle{plain}

\end{document}